\documentclass[11pt]{article}
\usepackage{url}
\usepackage{latexsym,color,amsmath,amsthm,amssymb,amscd,amsfonts,inputenc,bbm}
\usepackage{graphicx} 
\usepackage{scalefnt}
\usepackage[font=small,labelfont=bf]{caption}
\usepackage{enumitem}

\usepackage{amsopn}
\usepackage{relsize}
\usepackage{hyperref}
\usepackage{mathrsfs}
\usepackage{mathtools}
\usepackage[dvipsnames]{xcolor}
\usepackage{fancyhdr}

\newtheoremstyle{nonum}{}{}{\itshape}{}{\bfseries}{.}{ }{\thmnote{#3}}

\newtheorem{thm}{Theorem}%[section]%[subsection]
\newtheorem*{thm*}{Theorem}

\newtheorem{cor}[thm]{Corollary}
\newtheorem*{cor*}{Corollary}
\newtheorem{lem}[thm]{Lemma}
\newtheorem*{lem*}{Lemma}

\newtheorem*{rem*}{Remark}

\newtheorem*{conj*}{Conjecture}

\newtheorem*{definition*}{Definition}

\newtheorem*{fact*}{Fact}

\newtheorem*{rems*}{Remarks}

\theoremstyle{nonum}

\newcommand{\R}{\mathbb R}
\newcommand{\RR}{\mathbb R}

\newcommand{\Sph}{\mathbb S}

\newcommand{\iprod}[2]{\langle #1,#2 \rangle} % Inner product %

\newcommand{\vol}{{\rm{Vol}}}

\makeatletter
\def\moverlay{\mathpalette\mov@rlay}
\def\mov@rlay#1#2{\leavevmode\vtop{%
		\baselineskip\z@skip \lineskiplimit-\maxdimen
		\ialign{\hfil$\m@th#1##$\hfil\cr#2\crcr}}}
\newcommand{\charfusion}[3][\mathord]{
	#1{\ifx#1\mathop\vphantom{#2}\fiי
		\mathpalette\mov@rlay{#2\cr#3}
	}
	\ifx#1\mathop\expandafter\displaylimits\fi}
\makeatother

\begin{document}
	\title{Brunn-Minkowski Inequalities for Radial Moments}
 \author{Shay Sadovsky}
	\maketitle

\begin{abstract}
 In this short note we present a proof of a Brunn-Minkowski inequality for $p$-moments when $p\in [0,2]$, thus extending Lutwak's conjectured Brunn-Minkowski inequality for $q$-quermassintegrals in the range $q\in [n,n+2]$ for origin-symmetric nonempty compact convex sets.
\end{abstract}

\section{Introduction}
Define the $p$-th radial moment of a set by $\mu_p(A) = \int_A |x|^p dx$. In \cite{lutwak1975} Lutwak introduced the dual quermassintegrals, defined by
\begin{equation*}\label{eq:def-radial}
	\widetilde{V}_{q}(K)  = \frac{1}{n} \int_{\Sph^{n-1}}  \rho_{K}^q(u)\, d\sigma(u),
\end{equation*}
where $\Sph^{n-1}$ is the usual $n-1$ dimensional unit sphere, $\sigma$ the uniform measure on it, and $\rho_K(x) = \sup\{\lambda \ge 0: \lambda x \in K\}$ is the radial function of the convex body $K$.
By passing to polar coordinates, one can see that on compact convex sets containing the origin and $q>0$,
$$\widetilde{V}_{q}(K) = \frac{q}{n}\mu_{q-n}(K).$$

The Brunn-Minkowski inequality for the 2-moment was already shown by Hadwiger in \cite{hadwiger1956konkave}.
The following result was conjectured by Lutwak for $q=2,\dots, n-1$ and subsequently proved in \cite{sadovsky-zhang} for all $q\in (0,n]$:
\begin{thm*}\label{thm:SZ-BM}
	Let $K,T$ be origin-symmetric convex bodies in $\RR^n$. Then, for $0< q \le n$, $q\in \R$,
	\begin{equation*}\label{eq:BM-Wj}
		 \widetilde{V}_{q}(K+ T)^{\frac{1}{q}} \ge \widetilde{V}_{q}(K)^{\frac{1}{q}}
 + \widetilde{V}_{q}(T)^{\frac{1}{q}}.
	\end{equation*}
\end{thm*}

In this note, we extend the above theorem to its full possible range, i.e. $q\le n+2$, an upper bound corresponding to Hadwiger's result, which was established in \cite{li2026brunn}.

\begin{thm}\label{thm:BM}
	Let $K,T$ be origin-symmetric non-empty compact convex sets in $\RR^n$. Then, for $n\le q \le n+2$, $q\in \R$,
	\begin{equation*}\label{eq:BM-new}
		 \widetilde{V}_{q}(K+ T)^{\frac{1}{q}} \ge \widetilde{V}_{q}(K)^{\frac{1}{q}}
 + \widetilde{V}_{q}(T)^{\frac{1}{q}}.
	\end{equation*}
    Equivalently, for any $p \in [0,2]$,
    \[ \mu_p(K+T)^{1/(n+p)} \ge \mu_p(K)^{1/(n+p)} + \mu_p(T)^{1/(n+p)}.\]
    When $K$ and $T$ have non-empty interior, equality holds if and only if they are dilates.
\end{thm}

This proof is similar in nature to the original method presented by Hadwiger, reducing the inequality to a comparison of directional moments, which we define as 
$$\mu_{u,p}(K)=\int_K |\iprod{x}{u}|^p dx.$$

\textbf{Declaration of AI use.} The author had found some simple methods to prove the inequality in the range $q\in [n,n+1]$ using an LLM, which relied on directional moments on half-spaces. Understanding the proof, the author requested that the LLM try to expand the proof by utilizing other combinations of directional moments on subsets, after which the model presented a proof that contained the key idea presented in this note -- a reduction to the 2-dimensional, 2-directional problem. After simplifying the the proof in $\R^2$ using classical convexity, the author reworked the proof into what is presented in this manuscript. The author takes full responsibility for the argument and its correctness.

\textbf{Acknowledgmen.} The author is supported by the Weizmann Institute postdoctoral award. The author is also grateful to Rotem Assouline and Jaume de Dios Pont for encouraging her to publish this note.

\section{The planar case}
We begin by proving Theorem \ref{thm:BM} in $\R^2$, which was already shown by Tao in \cite{tao2026l_p}. However, the proof we present is much simpler and will imply a corollary which is the base case to the full theorem.

To present the proof, denote the unit sphere in $\R^n$ by $\Sph^{n-1} = \{x\in \RR^n: |x|=1\}$. We make the following useful observation, that the $p$-th moment may be obtained by integrating over the directional moments
    \begin{align}\label{eq:spherical-integral}
        \int_{\Sph^{n-1}}& \mu_{u,p}(K) d\sigma(u) = \int_K |x|^p \int_{\Sph^{n-1}}
  \left|\left\langle \frac{x}{|x|},u \right\rangle\right|^p d\sigma(u) dx\\
&= \int_K |x|^p
  \int_{\Sph^{n-1}} |u_1|^p d\sigma(u) dx= c_{p,n} \mu_p(K).\nonumber
    \end{align} 
Thus, we prove a Brunn-Minkowski inequality for all directional moments. Our first step is to prove it for bodies of equal area.
\begin{lem}\label{lem:planar}
    Let $u\in \Sph^1$ and let $K,T\subset \R^2$ be origin-symmetric compact convex sets of equal area. Then, for all $p\in [0,2]$,
    \[ \mu_{u,p}\left( \frac{K+T}{2} \right) \ge \frac{\mu_{u,p}(K)+\mu_{u,p}(T)}{2}.\]
    When $\vol(K)=\vol(T)>0$ equality holds if and only if $K=T$.
\end{lem}

\begin{proof}
    Assume without loss of generality that $u=e_1$, in which case $d\mu_{u,p} = |x|^pdxdy$ (in coordinates $(x,y)$). Then, notice that the Steiner symmetrizations $S(K)$ and $S(T)$ of $K$ and $T$ with respect to the $x$-axis do not change their directional moments -- all points in the set $K\cap \{x = \alpha\}$ have density $|\alpha|^p$, thus changing their $y$ coordinate to symmetrize does not change the measure.

    As we started out with a centrally symmetric set in $\R^2$, the symmetrization above now makes $S(K)$ and $S(T)$ unconditional, so we will prove the inequality only in the positive quadrant, and multiply by 4 to get the desired conclusion. Replacing $K$ with  $S(K)\cap \R^2_+$ and $T$ with $S(T)\cap \R^2_+$, we continue with the proof.

    For $K$ define its width at height $y$ by
    \[w_K(y) = \max \{x \ge 0: \|(x,y)\|_K \le 1 \}\]
    where $\| \cdot \|_K$ is the gauge function of $K$, and similarly define $w_T$. Notice that this function is concave and continuous.

    Define the height function of $K$ $h_K(s)$ as the value for which $|K\cap \{y \le h_K(s)\}| = s$.    Define $h_T$ and $w_T$ similarly. By Fubini's theorem, it holds that
    \[\int_0^{h_K(s)} w_K(y)dy = s,\]
    and similarly for $T$. We will compare the rate of change along heights between the sum of the two sets and each set on its own.
    
    Differentiating both sides in $s$ and applying the fundamental theorem of calculus gives us the relationship
    \[h'_K(s)= \frac{1}{w_K(h_K(s))}, \ \ h'_T(s)= \frac{1}{w_T(h_T(s))}.\]
    
    Finally, notice the following relationship with the width and height in the average $(K+T)/2$: Since the point $(w_K(h_K(s)),h_K(s)) \in K$ and $(w_T(h_T(s)),h_T(s)) \in T$, that means that their average is in $(K+T)/2$. In particular, if we look at the height of this average point, denoted $h(s)=\frac{h_K(s)+h_T(s)}{2}$, the width at this height satisfies
    \[w_{(K+T)/2}(h(s)) \ge \frac{w_K(h_K(s))+w_T(h_T(s))}{2}.\]
    Write $a= w_K(h_K(s))$ and $b = w_T(h_T(s))$, so we can take the derivative of $h(s)$ in $s$
    \[h'(s)=\frac{h'_K(s)+h'_T(s)}{2}=\frac{1}{2}\left( \frac1a + \frac1b \right).\]

    Now we can compare the change in the directional moments. 
    \[ \frac{d}{ds}\int_0^{h_K(s)}\int_0^{w_K(y)} x^p dx dy = \frac{w_K(h_K(s))^{p+1}}{p+1} h'_K(s)
= \frac{a^{p+1}}{p+1}\cdot\frac{1}{a}
= \frac{a^p}{p+1},\]
and similarly for $T$
\[\frac{d}{ds}\int_0^{h_T(s)}\int_0^{w_T(y)} x^p dx dy = \frac{b^p}{p+1}.\]
Differentiating the change in the body $(K+T)/2$ at height $h(s)$, we apply the inequality for widths and our calculation of $h'(s)$ to get 
\[\frac{d}{ds}\int_0^{h(s)}\int_0^{w_{(K+T)/2}(y)} x^p dx dy \ge \frac{((a+b)/2)^{p+1}}{p+1}\frac{1}{2}\left( \frac1a + \frac1b \right) = \frac{((a+b)/2)^{p+2}}{(p+1)ab} .\]
Observe that the inequality 
\[\frac{((a+b)/2)^{p+2}}{ab} \ge \frac{a^p+b^p}{2}\] 
is true:
Indeed, 
For $a,b>0$ and $0<p\le 2$, the function $t\mapsto t^{p/2}$ is concave, and for $p=0$ this is the arithmetic-geometric inequality.
Thus Jensen's inequality gives
\begin{align*}
M_p
&= \left(\frac{(a^2)^{p/2}+(b^2)^{p/2}}{2}\right)^{1/p}
 \le \left(\frac{a^2+b^2}{2}\right)^{1/2}
 = M_2.
\end{align*}
Consequently, together with the fact that $\sqrt{ab}M_2 \le \left(\frac{a+b}{2}\right)^2$, we have
\begin{align*}
ab\,\frac{a^p+b^p}{2}
&= (\sqrt{ab})^{2-p}\left(\sqrt{ab}\,M_p\right)^p \le (\sqrt{ab})^{2-p}\left(\sqrt{ab}\,M_2\right)^p \\
&\le \left(\frac{a+b}{2}\right)^{2-p} \left(\frac{a+b}{2}\right)^{2p} =\left(\frac{a+b}{2}\right)^{p+2}.
\end{align*}

So, we can integrate our inequality in $s$. $h(s)$ runs from 0 to the height of $(K+T)/2$, which is exactly the height of $K$ and of $T$, by definition of Minkowski summation, and as the sets are convex corners of unconditional sets. Denoting this common height by $s^*$ we have
\begin{align*}
    &\int_{(K+T)/2} |x|^p dx dy = \int_0^{s^*} \frac{d}{ds}\int_0^{h(s)}\int_0^{w_{(K+T)/2}(y)} x^p dx dy \\
    &\ge \frac12 \left( \int_0^{s^*}\frac{d}{ds}\int_0^{h_K(s)}\int_0^{w_K(y)} x^p dx dy + \int_0^{s^*}\frac{d}{ds}\int_0^{h_T(s)}\int_0^{w_T(y)} x^p dx dy\right)\\
    &= \frac12 \left( \int_K |x|^p dxdy + \int_T |x|^p dxdy \right)
\end{align*}
which concludes the proof of the inequality.

The inequality is strict unless $a=b$, in which case $h'_K = h'_T$ for all $s$.
As these were Steiner symmetrals, go back to denoting them $S(K)$ and $S(T)$.
%Let $A=S(K_0)=S(T_0)$ be the common Steiner symmetral of the original
%bodies, and write $M=(K_0+T_0)/2$.
By the inclusion used at the beginning of the proof,
\[ S(K)=S(T)=\frac{S(K)+S(T)}{2}\subseteq S\left(\frac{K+T}{2} \right).
\]
Since Steiner symmetrization preserves the measure, equality in the statement of the lemma gives
\[\mu_{u,p}(S\left(\frac{K+T}{2} \right))
  =\mu_{u,p}\left(\frac{K+T}{2} \right)
  =\frac{\mu_{u,p}(K)+\mu_{u,p}(T}{2} =\mu_{u,p}(A).\]
Notice that $S\left(\frac{K+T}{2} \right)= S(K)$, otherwise positivity of $\mu_{u,p}$ would make the equality above strict. Since Steiner symmetrization
also preserves ordinary area, we have
\[ \vol\left(\frac{K+T}{2}\right) = \vol(K)=\vol(T).\]
This is equality in the ordinary Brunn--Minkowski inequality, hence $K$, $T$ are homothetic. Equal areas make them translates and their common center
of symmetry gives $K=T$.
\end{proof}

For the proof of the full theorem, we need a mixture of two directional moments.

\begin{cor}\label{cor:two-directions}
    Let $u,v\in \Sph^1$ and let $K,T\subset \R^2$ be origin-symmetric compact convex sets. Let $\mu = a \mu_{u,p} + b\mu_{v,p}$ for $p\in [0,2]$ and $a,b\ge 0$. Then, the measure $\mu$ is $1/(p+2)$-concave for Minkowski combinations, i.e.
    \[\mu(K+T)^{1/(2+p)} \ge \mu(K)^{1/(2+p)}+\mu(T)^{1/(2+p)}.\] 
    Equality holds for sets with non-empty interior, $t\in (0,1)$ and for $a+b>0$ if and only if the sets are dilates.
\end{cor}

\begin{proof}
    We assume $\vol(K)=\vol(T)$, in order to use Lemma \ref{lem:planar}, and by homogeneity of $\mu$ the result will follow for any two centrally symmetric compact convex sets -- see e.g. \cite[pg. 10]{shiri-book}.

    Recalling that $\mu_{u,p}$ and $\mu_{v,p}$ both satisfy the inequality of Lemma \ref{lem:planar}, we have, together with the means inequality,
    \begin{align*}
        \mu(K+T)^{1/(2+p)} = 2\left( a\mu_{u,p} \left(\frac{K+T}{2} \right)+b\mu_{v,p} \left(\frac{K+T}{2} \right) \right)^{1/(2+p)}\\
        \ge 2\left(\frac{\mu(K) + \mu(T)}{2} \right)^{1/(2+p)}\ge \mu(K)^{1/(2+p)}+\mu(T)^{1/(2+p)}.
    \end{align*}
    Now, for any $K, T$ of positive volume, the previous inequality gives 
    \[\mu((1-\lambda) K+\lambda T)^{1/(2+p)} \ge (1-\lambda)\mu(K)^{1/(2+p)} +\lambda\mu(T)^{1/(2+p)}\]
    for $\lambda = \frac{\sqrt{\vol(K)}}{ \sqrt{\vol(K)} +\sqrt{\vol(T)}}$. Thus, the continuous function $f(s) = \mu((1-s)K+sT)^{1/(2+p)}$ satisfies the concavity assumption for at least one point in every interval $[s,t]$, and hence is concave, thus completing the proof. 

    If $a+b>0$ and the bodies are not dilates, the equal-area bodies $(1-\lambda)K$ and $\lambda T$ are distinct, so Lemma~\ref{lem:planar} gives strict inequality at this $\lambda$ - thus $f$ is not affine and the full inequality is strict.
    \end{proof}

\section{Proof of the theorem}
In this section, we will use a simple lemma to reduce the theorem in $\RR^n$ to $\RR^2$.

\begin{lem}\label{lem:lift}
Let $j,m\ge 1$ and $p\ge 0$. Let $w$ be a continuous, nonnegative,
$p$-homogeneous density on $\mathbb R^j$, positive almost everywhere.
Write
\[ w(A)=\int_A w(y)\,dy,
  \qquad
  w_m(C)=\int_C w(y)\,dy\,dz,
  \quad C\subset\mathbb R^j\times\mathbb R^m.
\]
Suppose that, for all origin-symmetric compact convex sets
$K, T \subset \R^j$ and all $t\in[0,1]$,
\[w((1-t)K+tT)^{1/(j+p)} \ge (1-t)w(K)^{1/(j+p)}+t\,w(T)^{1/(j+p)}.\]
Then, for all origin-symmetric compact convex sets
$K,T\subset \R^{j+m}$ and all $t\in[0,1]$,
\[w_m((1-t)K+tT)^{1/(j+m+p)} \ge (1-t)w_m(K)^{1/(j+m+p)} +t\,w_m(T)^{1/(j+m+p)}.\]
If equality in dimension $j$ forces the sets to be dilates, the same holds for equality in dimension $j+m$.
\end{lem}

\begin{proof}
We will prove by induction on $0\le k\le m$ that
$w_k^{1/(j+k+p)}$ is concave along Minkowski combinations. The base case $k=0$ is given by the hypothesis on $w$.

Suppose the claim holds for some $0\le k<m$. 
Let $K,T \subset \R^{j+k+1}$ be origin-symmetric convex bodies and let
$0<t<1$. We will use points $(x,u) \in \R^{j+k}\times \R$.

For $K$, its $x$-fiber over $\R^{j+k}$ is $K_x=\{u\in \R: (x,u)\in K\}$, and we denote the $s$-level set of $K$ by $L_K(s)=\{x\in \R^{j+k}: |K_x|\ge s\}$ for $s>0$. Notice that each level set is compact, convex and origin-symmetric, since the fibers come in symmetric pairs $K_x=-K_{-x}$. Layer cake decomposition tells us that 
$$\int_0^\infty w_k(L_K(s)) ds = w_{k+1}(K).$$
We use similar notations for $T$ and $M=(1-t)K+tT$.

By the layer cake formula we are motivated to show that the level sets satisfy a Brunn-Minkowski inequality. Indeed, let $x\in L_K(r)$ and $y\in L_T(s)$. Then, by definition of Minkowski addition,
$$(1-t)K_x + tT_y \subset M_{(1-t)x+ty},$$ and by choice of $x$ and $y$, we know that the right hand side has length at least $(1-t)r+ts$. Thus, $$(1-t)L_K(r)+ t L_T(s) \subset L_M((1-t)r+ts).$$

The induction assumption in $\R^{j+k}$ gives
\[w_k(L_M((1-t)r+ts))^{1/(j+k+p)} \ge (1-t)w_k(L_K(r))^{1/(j+k+p)}+ t w_k(L_T(s))^{1/(j+k+p)}.\]
The Borell-Brascamp-Lieb inequality \cite{brascamp1976extensions} together with the layer cake formula above gives us
\[w_{k+1}(M)^{1/(j+k+1+p)} \ge (1-t)w_{k+1}(K)^{1/(j+k+1+p)}+ tw_{k+1}(T)^{1/(j+k+1+p)}.\]

Let us show that if equality in dimension $j+k$ forces the sets to be dilates, the same holds in dimension $j+k+1$. Assume that their $w_{k+1}$ weight is equal, by homogeneity the equality will follow for all weights.

Equality holds in the induction step if it holds in the Borell-Brascamp-Lieb inequality. This in turn implies that there must be equality in the original condition for almost every $s\ge 0$ (the functions are 1-dimensional and cannot be shifted or scaled) (see \cite{boroczky-book} for the characterization of equality cases in Borell-Brascamp-Lieb and Prekopa-Leindler inequalities). By the induction assumption, that implies that the level sets of all sets are dilates, and as they have the same mass we conclude $L_K(s)=L_T(s)$. As we had an equality, this must also imply $L_M(s)=L_M(s)$. Intgrating with respect to the usual Lebesge measure, we find that 
\[\vol(K)=\vol(T)=\vol((1-t)K+tT)\]
and thus the equality cases of Brunn-Minkowski force the sets $K$ and $T$ to be dilates.
\end{proof}

We are now ready to prove the main theorem. We remark that this proof also relies on the general assumption that the sets are of equal moments, and the renormalization is simple (e.g. \cite[pg. 10]{shiri-book}).

\begin{proof}[Proof of Theorem 1]
    Assume $n\ge 2$ and $t\in (0,1)$. Let $K,T \subset \RR^n$ with $\mu_p(K)=\mu_p(T)=1$, and let $M=(1-t)K+tT$. We will find a plane $E$ containing two vectors $u,v$ and weights $a,b\ge0$ with $a+b=1$ such that the measure $\mu = a \mu_{u,p} + b\mu_{v,p}$ satisfies
    \[\mu(K)=\mu(T) \text{ and } \mu(M)-\mu(K) \le c_{n,p} \left( \mu_p(M)-\mu_p(K)\right).\]
    If both conditions are satisfied, then Lemma \ref{lem:lift} shows that $\mu(M)-\mu(K) \ge 0$ in $\RR^n$ whenever the same inequality holds in $E$. Then, the planar Corollary \ref{cor:two-directions} indeed shows this holds in $E$. From this, we may conclude $\mu_p(M)\ge 1$, which by a standard renormalization trick implies that $\mu_p$ is $\frac{1}{(n+p)}$-concave on origin-symmetric compact convex sets, thus completing the proof.

To this end, for each direction $u$ we define two functions
\[d(u) = \mu_{u,p}(K) - \mu_{u,p}(T), \qquad
    e(u) = \mu_{u,p}(M) - \mu_{u,p}(K) - c_{n,p}(\mu_p(M) - \mu_p(K)).\]

By \eqref{eq:spherical-integral} both functions integrate to 0 on the sphere, and since they are continuous the set  $\{d=0\}$ is non-empty.
Recall that we require non-negative $a+b =1$ satisfying
$ad(u) + bd(v) = 0$ and $ae(u) +b e(v) \le 0$.

If some $u$ satisfies $d(u)=0$ and $e(u)\le 0$, choose $v=u$, $a=1$, and $b=0$.
Otherwise $e(u)>0$ on the set $\{d=0\}$.
Denoting $S_+ = \{d>0\}$ and
$S_- = \{d<0\}$ we have that,
\[ \int_{S_+} d(u)\,d\sigma(u) = \int_{S_-} [-d(v)]\,d\sigma(v) =m > 0, \]
 -- if $m=0$ then the set $\{d=0\}$ would have measure 1 and as we have assumed $e>0$ on this set, that would contradict the statement of \eqref{eq:spherical-integral} that $\int e d\sigma = 0$. We also record the implication that $S_+$ and $S_-$ then have positive measure.
 
Hence, we have
\begin{align*}
        \int_{S_+}\int_{S_-}
        (-d(v)e(u) + d(u)e(v))   d\sigma(v) d\sigma(u)  = m \int_{S_+ \cup S_-} e d\sigma  = -m \int_{\{d=0\}} e d\sigma \le 0.
\end{align*}

Now, since $S_+ \times S_-$ has positive measure, there exists a pair of directions
$u,v$ for which \[[-d(v)]e(u) + d(u)e(v) \le 0.\] For this pair choose
\[  a = \frac{-d(v)}{d(u)-d(v)}, \qquad
    b = \frac{d(u)}{d(u)-d(v)}.\]
These coefficients are positive, sum to one, and give
$a d(u) + b d(v) = 0$. Dividing the inequality we have for $u,v$ 
by $d(u)-d(v)>0$ gives $a e(u) + b e(v) \le 0$.
Thus, we have found the plane $E$ containing $u,v$ and a measure $\mu = a\mu_{u,p}+b\mu_{v,p}$ which satisfies both required inequalities, as required.

If equality holds for the normalized bodies, $\mu_p(M)=1$ forces $0\le\mu(M)-\mu(K)\le0$. The equality statements of Corollary~\ref{cor:two-directions} and Lemma~\ref{lem:lift} give dilates, and the normalization gives $K=T$. 
\end{proof}

\bibliographystyle{amsplain}
\addcontentsline{toc}{section}{\refname}\bibliography{intrinsic}
\end{document}